\documentclass[a4paper,11pt]{article}
\usepackage[T1]{fontenc}
\usepackage{lmodern}
\usepackage[margin=29mm,top=28mm,bottom=29mm,headheight=15pt,headsep=14pt]{geometry}
\usepackage{amsmath,amssymb,amsthm,mathtools}
\usepackage{xcolor,fancyhdr,titlesec,booktabs,tikz}
\definecolor{ink}{HTML}{173553}
\definecolor{sea}{HTML}{12645D}
\definecolor{muted}{HTML}{466175}
\usepackage[colorlinks=true,linkcolor=ink,citecolor=sea,urlcolor=sea,
            bookmarksnumbered=true]{hyperref}
\hypersetup{pdftitle={Müntz Approximation on Compact Sets of Lebesgue Measure Zero},
 pdfauthor={Yi-Qiu Mao and Zhi-Yi Wu},
 pdfsubject={Uniform approximation by integer powers with gaps tending to infinity},
 pdfkeywords={Müntz--Szász theorem, compact null sets, binomial tails, logarithmic capacity}}
\titleformat{\section}{\large\bfseries\color{ink}}{\thesection.}{.5em}{}
\titleformat{\subsection}{\normalsize\bfseries\color{ink}}{\thesubsection.}{.5em}{}
\titlespacing*{\section}{0pt}{2.6ex plus .7ex minus .3ex}{1.3ex}
\titlespacing*{\subsection}{0pt}{2.1ex plus .5ex minus .3ex}{.9ex}
\newtheoremstyle{main}{8pt}{8pt}{\itshape}{}{\bfseries\color{ink}}{.}{.5em}{}
\theoremstyle{main}
\newtheorem{theorem}{Theorem}

\newtheorem{lemma}{Lemma}[section]
\newtheorem{proposition}[lemma]{Proposition}
\newtheorem{corollary}[lemma]{Corollary}
\theoremstyle{remark}
\newtheorem*{remark}{Remark}
\numberwithin{equation}{section}
\newcommand{\N}{\mathbb N}
\newcommand{\M}{\mathcal M}
\newcommand{\Mp}{\mathcal M_+}
\newcommand{\ZK}{C_*}
\newcommand{\spec}{\operatorname{spec}}
\newcommand{\caplog}{\operatorname{cap}}
\newcommand{\dd}{\,d}
\newcommand{\norm}[1]{\lVert #1\rVert}
\newcommand{\cl}[2]{\overline{#1}^{\,#2}}
\newcommand{\step}[2]{\par\medskip\noindent\textbf{\color{ink}Step #1.}\enspace\textit{#2.}\enspace}
\newcommand{\doi}[1]{\href{https://doi.org/#1}{\texttt{\footnotesize #1}}}
\newcommand{\vol}[1]{\textbf{#1}}
\begin{document}
\thispagestyle{plain}
\begin{center}
{\LARGE\bfseries\color{ink} M\"untz Approximation on Compact Sets\\[5pt]
of Lebesgue Measure Zero\par}
\medskip
{\large Yi-Qiu Mao \quad and \quad Zhi-Yi Wu\textsuperscript{*}\par}
\smallskip
{\small School of Mathematics and Information Science, Guangzhou University,\\
Guangzhou, 510006, P.~R.~China\par
\href{mailto:yqmao@gzhu.edu.cn}{\texttt{yqmao@gzhu.edu.cn}}\qquad
\href{mailto:zhiyi_wu2021@163.com}{\texttt{zhiyi\_wu2021@163.com}}\par}
{\footnotesize\textsuperscript{*}Corresponding author\par}
\end{center}

\begin{list}{}{\setlength{\leftmargin}{1.35em}\setlength{\rightmargin}{1.35em}}
\item\small
\textbf{Abstract.}
We characterize the compact sets \(K\subset[0,\infty)\) on which the classical Müntz criterion holds. For every compact set \(K\) of Lebesgue measure zero and every \(\tau>0\), we construct an infinite set \(\Gamma\) of positive integers such that
\[
\sum_{k\in\Gamma}\frac1k<\tau
\]
and the linear span of \(1\) and \(x^k\), \(k\in\Gamma\), is dense in \(C(K)\). The density persists after the removal of any finite number of exponents.
The powers \(x^k\), \(k\in\Gamma\), alone have dense span in \(L^p(K,\nu)\) for every \(0<p<\infty\) and every finite positive Borel measure \(\nu\) on \(K\) with \(\nu(\{0\})=0\).
Together with the positive-measure theorem of Borwein and Erdélyi, our result shows that the classical Müntz criterion holds on a compact set if and only if the set has positive Lebesgue measure. This answers four questions posed by Erdélyi. The proof is elementary and constructive.
For every proper Müntz closure in \(C(K)\), we also determine a radius \(R>0\) (equal to \(1\) for the ternary Cantor set) such that each member agrees on \(K\cap(0,R)\) with a function analytic on \((0,R)\).

\end{list}

\section{Introduction and main results}\label{intro}

Let $0<\lambda_1<\lambda_2<\cdots$ and $\Lambda=\{\lambda_n:n\ge1\}$.
We write
\[
 \Mp(\Lambda)=\operatorname{span}\{x^\lambda:\lambda\in\Lambda\},\qquad
 \M(\Lambda)=\operatorname{span}\{1\}+\Mp(\Lambda),\qquad
 S(\Lambda)=\sum_{\lambda\in\Lambda}\frac1\lambda .
\]
The spans consist of finite linear combinations, and $0^\lambda=0$ for
$\lambda>0$. We call $\Lambda$ \emph{sparse} if $S(\Lambda)<\infty$.
For a compact set $K\subseteq[0,\infty)$, let $|K|$ denote its Lebesgue
measure and let $\norm{\cdot}_K$ denote the uniform norm on $C(K)$.

The classical M\"untz--Sz\'asz theorem states that
\begin{equation}\label{classical}
 \cl{\M(\Lambda)}{C[0,1]}=C[0,1]
 \quad\Longleftrightarrow\quad
 S(\Lambda)=\infty .
\end{equation}
For sequences tending to infinity this criterion was anticipated by
Bernstein \cite[p.~264]{Bernstein} and proved by M\"untz \cite{Muntz}
in 1914 and Sz\'asz \cite{Szasz} in 1916. For the more general case of
distinct positive exponents see Borwein and Erd\'elyi \cite{BE96}.
Historical accounts and proofs of \eqref{classical} may be found in
\cite{Almira,BEbook,Pinkus}.

We characterize the compact sets $K\subseteq[0,\infty)$ for which
$[0,1]$ can be replaced by $K$ in \eqref{classical} for every increasing
sequence $\Lambda$. The sufficiency of $S(\Lambda)=\infty$ follows by
extending functions in $C(K)$ to an interval $[0,R]$ containing $K$
and rescaling. The question is therefore whether a sparse system can
be dense in $C(K)$.

The work of Clarkson and Erd\H{o}s \cite{CE} and Schwartz
\cite{Schwartz} on the closure of M\"untz spaces settles the case in
which $K$ contains a nondegenerate interval. Indeed, if $S(\Lambda)<\infty$,
every uniform limit of polynomials in $\M(\Lambda)$ on $[a,b]$,
$0\le a<b$, is real analytic on $(a,b)$
\cite[\S6]{BE97}. Erd\'elyi \cite{ErdFull} proved the full closure theorem
on $[0,1]$ for arbitrary distinct positive exponents. To treat sets of
positive measure with empty interior, one can use a Remez inequality.

Borwein and Erd\'elyi bounded a M\"untz
polynomial on an interval in terms of its values on a measurable set
to the right of the interval. They established the bound first for
lacunary sequences \cite{BE93} and then for general increasing sequences
\cite[Theorem~5.1]{BE97}. More precisely, if $S(\Lambda)<\infty$ and
$s>0$, their bounded Remez inequality gives
\begin{equation}\label{remez}
 \norm{P}_{[0,\rho]}\le C(\Lambda,s)\norm{P}_A
 \qquad(P\in\M(\Lambda),\ A\subseteq[\rho,1],\ |A|\ge s),
\end{equation}
where $A$ is measurable and the constant is independent of $\rho$, $A$
and the number of terms of $P$. If $K\subseteq[0,1]$ has positive measure,
choose $\rho>\min K$ so that $A=K\cap[\rho,1]$ has positive measure.
By \eqref{remez}, every function in the uniform closure of $\M(\Lambda)$
on $K$ that vanishes on $A$ must vanish at $\min K$. This excludes
$x\mapsto\max\{\rho-x,0\}$ and gives the necessity of divergence on
compact sets of positive measure \cite[Theorem~6.2]{BE97}.

Whether the classical M\"untz criterion holds on any compact null
set remained open, although examples of its failure were known. For every sparse $\Lambda$, Borwein and Erd\'elyi
\cite[Theorem~4]{BE93} constructed a strictly increasing sequence
$x_n\to1$ such that $\M(\Lambda)$ is dense in $C(K)$ for
$K=\{x_n:n\ge1\}\cup\{1\}$. They also observed that $K$ could be
chosen to be perfect \cite[p.~373]{BE93}. For related results on
countable compact sets see \cite{AlmiraCount,Almira}.

In these examples $K$ depends on $\Lambda$. Given a compact null
set $K$, can one always find a sparse $\Lambda$ for which $\M(\Lambda)$
is dense in $C(K)$? Erd\'elyi \cite[Problems~5.5--5.8]{ErdSurvey}
asked which compact sets satisfy the classical criterion, singling
out the ternary Cantor set. We show that every compact null set
admits such a sparse sequence.

\begin{theorem}\label{classification}
A compact set $K\subseteq[0,\infty)$ has positive Lebesgue measure if and
only if, for every strictly increasing sequence of positive real exponents
$\Lambda=\{\lambda_1,\lambda_2,\ldots\}$, one has
\begin{equation}\label{criterion}
 \cl{\M(\Lambda)}{C(K)}=C(K)
 \quad\Longleftrightarrow\quad S(\Lambda)=\infty .
\end{equation}
\end{theorem}

The new part of Theorem~\ref{classification} follows from the next
result. We write $\N=\{1,2,\ldots\}$ and
\[
 \ZK(K)=\{f\in C(K): f(0)=0\ \text{if }0\in K\}.
\]
In particular, $\ZK(K)=C(K)$ when $0\notin K$.

\begin{theorem}\label{sparse}
Let $K\subseteq[0,\infty)$ be compact with $|K|=0$. For every $\tau>0$
there is an infinite set $\Gamma=\{k_1<k_2<\cdots\}\subseteq\N$ such that
\begin{equation}\label{gaps}
 \sum_{n=1}^{\infty}\frac1{k_n}<\tau,\qquad
 k_{n+1}-k_n\longrightarrow\infty .
\end{equation}
For every finite $F\subseteq\Gamma$ one has
\begin{equation}\label{closures}
 \cl{\Mp(\Gamma\setminus F)}{C(K)}=\ZK(K),\qquad
 \cl{\M(\Gamma\setminus F)}{C(K)}=C(K).
\end{equation}
\end{theorem}

Theorem~\ref{classification} now follows from the positive-measure
theorem of Borwein and Erd\'elyi \cite[Theorem~6.2]{BE97} and
Theorem~\ref{sparse} with $F=\varnothing$. The table summarizes the
answers to Erd\'elyi's questions \cite{ErdSurvey,ErdSlides}.
Here the criterion is \eqref{criterion} for every increasing $\Lambda$.
Section~\ref{cantor} gives the lower bound for the logarithmic capacity
of the ternary Cantor set $K_3$.

\begin{center}
\small
\renewcommand{\arraystretch}{1.22}
\begin{tabular*}{\linewidth}{@{\extracolsep{\fill}}lll@{}}
\toprule
Problem & Question & Answer\\
\midrule
5.5 & Which compact sets satisfy the criterion? & Exactly those of positive measure.\\
5.6 & Does positive logarithmic capacity suffice? & No. $\caplog(K_3)\ge1/9$.\\
5.7 & Does the criterion hold on $K_3$? & No. $|K_3|=0$.\\
5.8 & Can it hold on any compact null set? & No, by Theorem~\ref{sparse}.\\
\bottomrule
\end{tabular*}
\end{center}

The key to Theorem~\ref{sparse} is to approximate $1$ away from the
origin. After removing a small neighborhood of zero, we cover the
rest of $K$ by finitely many disjoint intervals of arbitrarily small
total length. On each interval a tail of the Bernstein basis
approximates $1$ using only high powers. The shorter the interval
relative to its distance from zero, the smaller we can make the
reciprocal sum of their degrees. We treat the intervals from left to
right, correcting the error on each without increasing it on the
preceding ones. Multiplying by polynomials that vanish at zero then
gives simultaneous approximations to $x,\ldots,x^s$ on all of $K$.
The degrees used at successive stages form $\Gamma$.

\section{Proof of Theorem B}\label{construction}

For a polynomial $Q$, let $\spec Q$ denote the set of degrees of its
nonzero terms. We first construct a polynomial that approximates $1$
on $[a,b]$ and stays between $0$ and $1$ to its left. The lower
bound on its degrees will allow us to control their reciprocal sum.
Such polynomials are examples of incomplete polynomials \cite{SV}.
For approximation by strongly incomplete polynomials on compact sets
of logarithmic capacity zero, see \cite[Theorem~1]{CM}.

\begin{lemma}\label{one}
Let $0<a\le b\le1$, $0<\theta<a/b$, $n\in\N$ and $m=\lceil n\theta\rceil$.
Define
\begin{equation}\label{poly}
 B(x)=\sum_{k=m}^{n}\binom nk
              \left(\frac{x}{b}\right)^k\left(1-\frac{x}{b}\right)^{n-k}.
\end{equation}
Then $\spec B\subseteq[m,n]\cap\N$, $0\le B\le1$ on $[0,b]$, and
\begin{equation}\label{onetwo}
 \norm{1-B}_{[a,b]}\le\frac{1}{4n(a/b-\theta)^2},\qquad
 \norm{1-B}_{[0,1]}\le (2/b)^n .
\end{equation}
\end{lemma}

\begin{proof}
Each summand is divisible by $x^m$ and has degree at most $n$.
For $0\le x\le b$ put $u=x/b$ and let $X$ have the binomial distribution
with parameters $n,u$. Then $B(x)=\Pr\{X\ge m\}$. For $x\in[a,b]$ we
have $u\ge a/b>\theta$. Since $X$ is integer valued, Chebyshev's
inequality gives
\begin{align*}
 1-B(x)&=\Pr\{X<m\}=\Pr\{X/n<\theta\}\\
       &\le\Pr\{|X/n-u|\ge u-\theta\}
        \le\frac{u(1-u)}{n(u-\theta)^2}
        \le\frac1{4n(a/b-\theta)^2}.
\end{align*}
The binomial identity gives $1-B$ as the sum over $0\le k<m$ in
\eqref{poly}, even for $x>b$. Thus, on $[0,1]$,
\[
 |1-B(x)|\le \bigl(|x/b|+|1-x/b|\bigr)^n\le(2/b)^n .
 \qedhere
\]
\end{proof}

\begin{remark}
The same polynomial has the integral representation
\begin{equation}\label{beta}
 B(bu)=\frac{\displaystyle\int_0^u t^{m-1}(1-t)^{n-m}\dd t}
              {\displaystyle\int_0^1 t^{m-1}(1-t)^{n-m}\dd t}
 \qquad (0\le u\le1).
\end{equation}
Indeed, differentiating the sum in \eqref{poly} and cancelling successive
terms gives
\[
 \frac{d}{du}B(bu)=n\binom{n-1}{m-1}u^{m-1}(1-u)^{n-m}.
\]
The boundary values $B(0)=0$ and $B(b)=1$ prove \eqref{beta}.
For fixed $\theta$ the normalized density has mean $m/(n+1)\to\theta$ and variance
$m(n-m+1)/((n+1)^2(n+2))\to0$. Its mass above $a/b$ therefore tends to
zero, which also gives uniform convergence on $[a,b]$.
\end{remark}

The degrees from $m$ through $n$ satisfy
\begin{equation}\label{onecost}
 \sum_{k=m}^n\frac1k
 \le\frac{n-m+1}{m}\le\frac{1-\theta}{\theta}+\frac1{n\theta}.
\end{equation}
Taking $\theta$ close to $a/b$ from below makes the first term close to
$(b-a)/a$. With $\theta$ fixed, increasing $n$ makes both the second term
and the approximation error arbitrarily small.

\begin{proof}[Proof of Theorem~\ref{sparse}]
If $K\subseteq\{0\}$, take $\Gamma=\{N2^j:j\ge1\}$ with $N\in\N$
and $1/N<\tau$. Otherwise, rescaling by $\max K$ preserves nullity
and the exponents of the approximating polynomials, so we may assume
$\max K=1$.

We construct $\Gamma$ in successive finite blocks $\Gamma_s$.
Using only exponents in $\Gamma_s$, we approximate $x,\ldots,x^s$
on $K$ to within $2^{-s}$. Thus every fixed monomial of positive degree can be
approximated arbitrarily well even after finitely many blocks are
discarded. At stage $s$, let $M$ be the largest exponent used so far,
with $M=0$ at the first stage. We require
\begin{equation}\label{block}
 \Gamma_s\subseteq s\N,\qquad
 \min\Gamma_s>M+s,\qquad S(\Gamma_s)<\tau\,2^{-s-1}.
\end{equation}
The first two conditions give the desired separation both within and
between successive blocks. For the rest of this stage put
$\varepsilon=2^{-s}/3$ and $\eta=\tau\,2^{-s-1}$.

\step{1}{Reduce the problem to approximating $1$ away from zero}
To obtain exponents divisible by $s$, put $y=x^s$ and
$E=\{x^s:x\in K\}$. Since $x\mapsto x^s$ is Lipschitz on $[0,1]$,
$E$ is compact and null. Our targets are now $x^q=y^{q/s}$, $1\le q\le s$.
To control the error near zero, choose Bernstein polynomials $H_q$
of a common order $d$ such that
\begin{equation}\label{targets}
 \norm{y^{q/s}-H_q(y)}_{[0,1]}<\varepsilon
 \qquad (1\le q\le s).
\end{equation}
Indeed, the Bernstein polynomials
\[
 H_q(y)=\sum_{j=0}^d (j/d)^{q/s}\binom dj y^j(1-y)^{d-j}
\]
converge uniformly to $y^{q/s}$ as $d\to\infty$ \cite{Lorentz},
and there are only $s$ functions to approximate. The formula gives
$H_q(0)=0$ and $0\le H_q\le1$ on $[0,1]$.

By continuity we can choose $c\in(0,1)$ so small that
$\norm{H_q}_{[0,c]}<\varepsilon$ for every $q$. Since $E$ has measure
zero, we may also take $c\notin E$. We seek a single polynomial $P$
such that
\begin{equation}\label{uniform}
 0\le 1-P\le1\quad\text{on }[0,c],\qquad
 |1-P|\le\varepsilon\quad\text{on }E\cap[c,1].
\end{equation}
The same $P$ works for all $s$ targets. Indeed, for $y=x^s$,
\[
 x^q-H_q(x^s)P(x^s)
   =\bigl(y^{q/s}-H_q(y)\bigr)+H_q(y)\bigl(1-P(y)\bigr).
\]
On $E$ the first term is smaller than $\varepsilon$ in absolute value.
The second is at most $\varepsilon$ there, by the smallness of $H_q$
on $[0,c]$ and of $1-P$ on $E\cap[c,1]$. It remains to construct $P$
so that the exponents in the products $H_q(x^s)P(x^s)$ together
satisfy \eqref{block}.

\step{2}{Cover the part of $E$ to the right of $c$}
The compact null set $E\cap[c,1]$ contains $1$ and lies a positive
distance from $c$. Cover it by finitely many open intervals of total
length less than $c\eta/4$ whose closures lie to the right of $c$.
Taking closures, intersecting with $[0,1]$ and merging overlapping
or touching intervals, we obtain
\[
 c<a_1<b_1<a_2<b_2<\cdots<a_J<b_J\le1,\qquad
 E\cap[c,1]\subseteq\bigcup_{i=1}^J[a_i,b_i].
\]
The quantity in \eqref{onecost} depends on relative length. Our choice
of the cover gives
\begin{equation}\label{shortcover}
 \sum_{i=1}^J\frac{b_i-a_i}{a_i}
 \le\frac1c\sum_{i=1}^J(b_i-a_i)<\frac{\eta}{4}.
\end{equation}
We can therefore choose $\theta_i$ slightly below $a_i/b_i$ so that
\begin{equation}\label{theta}
 0<\theta_i<a_i/b_i,\qquad
 \sum_{i=1}^J\frac{1-\theta_i}{\theta_i}<\frac{\eta}{2}.
\end{equation}
For example, taking $1/\theta_i=b_i/a_i+\eta/(4J)$ adds exactly
$\eta/4$ to the sum in \eqref{shortcover}.

\step{3}{Choose the degrees from left to right}
Let $R_i$ denote the error in approximating $1$ after treating the
first $i$ intervals. Start with $R_0=1$. Once $R_{i-1}$ is fixed,
choose $n_i$ large enough that, with $m_i=\lceil n_i\theta_i\rceil$,
\begin{align}
 \frac{\norm{R_{i-1}}_{[0,1]}}{4n_i(a_i/b_i-\theta_i)^2}
     &\le\varepsilon, \label{chooseerror}\\
 s m_i>M+s,\qquad
 \frac{\deg R_{i-1}+d+1}{n_i\theta_i}
     &<\frac{\eta}{2J}. \label{choosedeg}
\end{align}
The first bound controls the error on $[a_i,b_i]$. The other two
control the degrees in Step~4. All three hold for sufficiently large
$n_i$ since $0<\theta_i<a_i/b_i$. Let $B_i$ be the polynomial in
Lemma~\ref{one} with parameters $a_i,b_i,\theta_i,n_i$, and set
\[
 R_i(y)=R_{i-1}(y)\bigl(1-B_i(y)\bigr).
\]
Although earlier factors may grow rapidly to the right of their own
intervals, Lemma~\ref{one} gives the explicit bound
$\norm{R_{i-1}}_{[0,1]}\le\prod_{h<i}(2/b_h)^{n_h}$.
We can use this bound in \eqref{chooseerror} when selecting $n_i$.

By \eqref{onetwo} and \eqref{chooseerror},
\[
 \norm{R_i}_{[a_i,b_i]}
 \le \norm{R_{i-1}}_{[0,1]}\norm{1-B_i}_{[a_i,b_i]}
 \le\varepsilon .
\]
For $h>i$ we have $[a_i,b_i]\subseteq[0,b_h]$. Hence
$0\le1-B_h\le1$ throughout $[a_i,b_i]$, and the estimate just obtained
persists through all later steps. In particular,
\[
 |R_J(y)|=|R_i(y)|\prod_{h>i}|1-B_h(y)|\le\varepsilon
 \qquad (a_i\le y\le b_i).
\]
On $[0,c]$ every factor lies in $[0,1]$. The cover in Step~2 now
shows that
\begin{equation}\label{product}
 P=1-R_J=1-\prod_{i=1}^J(1-B_i)
\end{equation}
satisfies \eqref{uniform}.

\step{4}{Count the exponents in all the products}
To see how each interval contributes to the reciprocal sum, write
$P=1-R_J$ as a telescoping sum. Then
\begin{equation}\label{telescope}
 H_qP=\sum_{i=1}^J H_q(R_{i-1}-R_i)
     =\sum_{i=1}^J H_qB_iR_{i-1}.
\end{equation}
Every degree in $B_i$ lies between $m_i$ and $n_i$. Multiplication by
$H_qR_{i-1}$ can increase it by at most $d+\deg R_{i-1}$, independently
of $q$. Thus for all $1\le q\le s$,
\[
 \spec(H_qB_iR_{i-1})\subseteq
 I_i:=[m_i,n_i+\deg R_{i-1}+d]\cap\N .
\]
Since $I_i$ is independent of $q$, we count its degrees only once. Using $m_i\ge n_i\theta_i$, we obtain
\begin{align*}
 S(I_i)
 &\le \frac{n_i-m_i}{m_i}+
          \frac{\deg R_{i-1}+d+1}{m_i}\\
 &\le \frac{1-\theta_i}{\theta_i}+
          \frac{\deg R_{i-1}+d+1}{n_i\theta_i}.
\end{align*}
The first term is controlled by the cover. The second accounts for
all earlier factors and for $H_q$, and is small by \eqref{choosedeg}.
Summing and using \eqref{theta}, we obtain
\[
 \sum_{i=1}^J S(I_i)<\frac{\eta}{2}+J\frac{\eta}{2J}=\eta .
\]

Returning to $x$, put
\[
 \Gamma_s=\bigcup_{i=1}^J\{sk:k\in I_i\},\qquad
 Q_{s,q}(x)=H_q(x^s)P(x^s).
\]
This block is nonempty. By \eqref{choosedeg} its least element exceeds
$M+s$, and $S(\Gamma_s)\le s^{-1}\sum_i S(I_i)<\eta/s\le\eta$.
This proves \eqref{block}. By \eqref{telescope} and Step~1 we have
\begin{equation}\label{stage}
 Q_{s,q}\in\Mp(\Gamma_s),\qquad
 \norm{x^q-Q_{s,q}}_K\le 2\varepsilon<2^{-s}
 \qquad(1\le q\le s).
\end{equation}

\step{5}{Pass to a single infinite sequence}
Set $\Gamma=\bigcup_{s\ge1}\Gamma_s$. By \eqref{block}, consecutive
exponents within $\Gamma_s$ differ by at least $s$, and the gap from
the preceding block exceeds $s$. The blocks are finite and nonempty,
so $\Gamma$ is infinite and its successive gaps tend to infinity.
Moreover,
\[
 S(\Gamma)=\sum_{s\ge1}S(\Gamma_s)
 \le\tau\sum_{s\ge1}2^{-s-1}=\frac{\tau}{2}<\tau .
\]

Fix a finite $F\subseteq\Gamma$ and $q\in\N$. For all sufficiently
large $s$ we have $s\ge q$ and $\Gamma_s\cap F=\varnothing$.
By \eqref{stage}, $Q_{s,q}$ then belongs to $\Mp(\Gamma\setminus F)$
and tends uniformly to $x^q$ on $K$. The closure thus contains every
polynomial with zero constant term.

These polynomials are dense in $\ZK(K)$. Indeed, given $f\in\ZK(K)$,
extend $f$ to $K\cup\{0\}$ by assigning the value zero at $0$ if necessary.
This extension is continuous. Approximate it uniformly by ordinary
polynomials and subtract from each polynomial its value at zero.
The subtraction at most doubles the error. Conversely, every positive
power vanishes at zero, so the closure is contained in $\ZK(K)$.
Adjoining the constant function $1$ gives all of $C(K)$, proving
\eqref{closures}.
\end{proof}

\begin{remark}
On $[a,b]$, Hoeffding's inequality \cite{Hoeffding} gives the sharper
bound $|1-B(x)|\le\exp\bigl(-2n(a/b-\theta)^2\bigr)$. This can reduce
the degrees required in Step~3. The estimate in Step~4 places no upper
bound on the largest degree.
\end{remark}
 
Theorem~\ref{sparse} also gives simultaneous approximation in $L^p$.
The only obstruction to omitting the constant is an atom at zero.

\begin{corollary}\label{measurecor}
Let $K$ and $\Gamma$ be as in Theorem~\ref{sparse}, and let $\nu$ be
a finite positive Borel measure supported on $K$. For $0<p<\infty$,
let $L^p_*(K,\nu)=L^p(K,\nu)$ if $\nu(\{0\})=0$. Otherwise let
$L^p_*(K,\nu)$ be the subspace of functions vanishing at zero.
Then for every finite $F\subseteq\Gamma$,
\begin{align*}
 \cl{\M(\Gamma\setminus F)}{L^p(K,\nu)}&=L^p(K,\nu),\\
 \cl{\Mp(\Gamma\setminus F)}{L^p(K,\nu)}&=L^p_*(K,\nu).
\end{align*}
\end{corollary}

\begin{proof}
By regularity, $C(K)$ is dense in $L^p(K,\nu)$ for all $p>0$.
Since $\norm{g}_{L^p(K,\nu)}\le\nu(K)^{1/p}\norm{g}_K$,
\eqref{closures} gives the first assertion. For the second, put
$\chi_n(x)=\min\{1,nx\}$. For every $g\in C(K)$, $\chi_ng\in\ZK(K)$
and $\chi_ng\to g\mathbf 1_{K\setminus\{0\}}$ in $L^p(K,\nu)$ by
dominated convergence. These limits are dense in $L^p_*(K,\nu)$.
By \eqref{closures} the closed span of the positive powers contains
all these limits. The opposite inclusion follows because each power
vanishes at zero and $L^p_*(K,\nu)$ is closed.
\end{proof}

\section{Uniform closure and applications}\label{examples}

\subsection{Analyticity of the uniform closure}\label{analyticsec}

For $S(\Lambda)<\infty$ and $|K|>0$, Borwein and Erd\'elyi
\cite[Theorem~6.1]{BE97} proved that functions in the uniform closure
are analytic up to the essential supremum of $K$. On a null set,
even a sparse system can be dense by Theorem~\ref{sparse}.
When density fails, the best approximation errors for monomials
determine a positive radius of analyticity.

\begin{proposition}\label{analytic}
Let $K\subseteq[0,1]$ be compact and suppose that
$H=\cl{\M(\Lambda)}{C(K)}\ne C(K)$. Put
\[
 d_m=\operatorname{dist}_{C(K)}(x^m,H),\qquad
 R=\sup_{m\in\N}d_m^{1/m},\qquad E=K\cap[0,R].
\]
Then $R>0$ is a left limit point of $K$. Every $f\in H$ agrees
on $K\cap(0,R)$ with a
holomorphic function on $\{z\in\mathbb C\setminus(-\infty,0]:|z|<R\}$.
For $\Lambda\subseteq\N$ one has $f(x)=a_0+\sum_{k\in\Lambda}a_kx^k$
on $K\cap[0,R)$, with convergence for $|x|<R$.
Every $g\in C(K)$ vanishing on $E$ belongs to $H$.
\end{proposition}

\begin{proof}
Polynomial density gives $R>0$, and $d_m\le(\max K)^m$.
For any finite signed measure $\mu$ annihilating $H$,
$|\int x^m\dd\mu|\le\norm{\mu}d_m$. Thus the Laurent series at
infinity of $\int(z-x)^{-1}\dd\mu(x)$ converges for $|z|>R$.
By Stieltjes inversion $\mu$ is supported on $E$. Duality gives
the last assertion and shows that the distances $d_m$ are unchanged
on restricting the approximation problem to $E$.

Fix $m$ with $d_m>0$. Let $V$ be the span of any $n\ge1$ powers
with exponents in $\Lambda$ greater than $m$. Choose a best
approximation $P\in V$ to $x^m$ on $E$. The error $Q=x^m-P$
alternates at $n+1$ points $0<t_0<\cdots<t_n$ of $E$.
Indeed, $Q(0)=0$, so its extremal set lies away from zero,
where the powers form a Chebyshev system.
Write $D=\norm{Q}_E\ge d_m$. Let $\ell_i$ be the cardinal functions
at these nodes in $\operatorname{span}\{1\}+x^{-m}V$.
Each $\ell_i$ has $n$ simple positive zeros. By Rolle's theorem
these account for all $n-1$ possible positive zeros of $\ell_i'$.
Thus $\operatorname{sgn}\ell_i(0)=(-1)^i$ and
$|\ell_i(x)|\le|\ell_i(0)|$ on $[0,t_0]$.
In the interpolation formula for $x^{-m}Q$ at zero all summands
have the same sign by alternation. Hence
\begin{equation}\label{cardinal}
 1=D\sum_{i=0}^n|\ell_i(0)|t_i^{-m},\qquad
 d_m^{1/m}\le D^{1/m}\le t_0<t_1\le R
\end{equation}
since $|\ell_0(0)|\ge1$. Thus $R$ is a left limit point of $K$.
Interpolating $x^{-m}P$ for any $P\in V$ gives
\begin{equation}\label{tailbound}
 |P(x)|\le x^m\sum_{i=0}^n |\ell_i(0)|t_i^{-m}|P(t_i)|
 \le \frac{x^m}{d_m}\norm{P}_E
 \qquad(0\le x\le d_m^{1/m}).
\end{equation}

By \eqref{classical}, $S(\Lambda)<\infty$. Let $H_m$ be the closed
span in $C(K)$ of the powers with $\lambda>m$. By \eqref{tailbound},
any sequence of sums of these powers that is uniformly Cauchy on $K$
is also uniformly Cauchy on $[0,d_m^{1/m}]$. This extends each member
of $H_m$ to that interval. Since adding a finite-dimensional space
preserves closedness, we can write $f\in H$ as a linear combination
of $1$ and the powers with $\lambda\le m$ plus a remainder in $H_m$.

By \eqref{cardinal}, $d_m^{1/m}<R$, so we can choose a subsequence
along which $d_m^{1/m}\uparrow R$. At each stage we split off the
next finite sum from the preceding remainder. By \eqref{tailbound}
this leaves the extension unchanged on each earlier interval.
The interval theorem \cite[Theorem~6.1]{BE97} now gives the claimed
analytic extension and, for integer exponents, the power series.
\end{proof}

If $K$ is perfect and $H\ne C(K)$, then $H$ has infinite codimension.
Choose disjoint open intervals $I,J\subset(0,R)$ meeting $K$.
The functions in $C(K)$ supported in $I$ form an infinite-dimensional
space. Its intersection with $H$ is trivial by the identity theorem,
since $K\cap J$ has a limit point in $J$. Thus adding or deleting
finitely many positive exponents preserves density on a perfect set.

\subsection{Cantor sets and logarithmic capacity}\label{cantor}

For an integer $b\ge3$, let
\begin{equation}\label{cantorset}
 K_b=\left\{\sum_{j=1}^{\infty}(b-1)\epsilon_j b^{-j}:
                       \epsilon_j\in\{0,1\}\right\}.
\end{equation}
The two similarities $x\mapsto x/b$ and $x\mapsto (b-1+x)/b$
retain the two outer subintervals at each step \cite{Hutchinson}.
After $m$ steps, $2^m$ closed intervals of length $b^{-m}$ cover $K_b$,
so $|K_b|\le(2/b)^m\to0$.
The short cover in \eqref{shortcover} is explicit for $K_b$. If $c$ is in a
gap, then at all sufficiently fine levels the intervals $[a_i,b_i]$
to its right satisfy
\[
 \sum_i \frac{b_i-a_i}{a_i}\le \frac1c\left(\frac2b\right)^m .
\]

\begin{center}
\begin{tikzpicture}[x=5.9cm,y=1cm]
\foreach \base/\start/\tone in {3/0/ink,4/1.19/sea}{
  \begin{scope}[shift={(\start,0)}]
    \node[anchor=west,inner sep=0pt,font=\small,text=\tone] at (0,.13)
       {$K_{\base}$\quad Level $m$ has total length $(2/\base)^m$.};
    \foreach \level in {0,...,4}{
      \pgfmathtruncatemacro{\lastindex}{2^\level-1}
      \foreach \idx in {0,...,\lastindex}{
        \pgfmathsetmacro{\xpos}{(\base-1)*(mod(\idx,2)+
          mod(floor(\idx/2),2)*\base+
          mod(floor(\idx/4),2)*\base^2+
          mod(floor(\idx/8),2)*\base^3)/\base^\level}
        \fill[\tone] (\xpos,-0.18-0.22*\level) rectangle
          (\xpos+1/\base^\level,-0.275-0.22*\level);
      }
    }
  \end{scope}
}
\end{tikzpicture}
\end{center}

\begin{corollary}\label{allbases}
For every $\tau>0$ there is a single $\Gamma$ satisfying \eqref{gaps}
such that, for every integer $b\ge3$ and every finite $F\subseteq\Gamma$,
\[
 \cl{\M(\Gamma\setminus F)}{C(K_b)}=C(K_b).
\]
Each $K_b$ also has positive logarithmic capacity. More precisely,
\begin{equation}\label{capacity}
 \caplog(K_b)\ge\frac{b-2}{b^2}.
\end{equation}
\end{corollary}

\begin{proof}
The set $K=\bigcup_{b\ge3}K_b$ is null and compact, since
$K_b\subseteq[0,1/b]\cup[1-1/b,1]$ and $0,1\in K_b$.
Apply Theorem~\ref{sparse} to $K$ and restrict to each $K_b$.

Let $X,Y$ be independent with the fair Bernoulli law $\sigma_b$
in \eqref{cantorset}. If $J$ is the first digit at which they
differ, then $\Pr\{J=j\}=2^{-j}$ and $|X-Y|\ge(b-2)b^{-J}$
by the gap at level $J$. The energy formula \cite{Ransford} gives
\[
 -\log\caplog(K_b)\le\mathbb E\log\frac1{|X-Y|}
 \le\mathbb E(J)\log b-\log(b-2)=2\log b-\log(b-2).
 \qedhere
\]
\end{proof}

In particular, $|K_3|=0$ and $\caplog(K_3)\ge1/9$, answering
Problems~5.6 and~5.7 of \cite{ErdSurvey}. The same exponents work
on the base-four set with digits $\{0,2\}$, since it is $(2/3)K_4$.

For the Bernoulli law $\nu$ on $K_b$ with digit probabilities
$1-\theta,\theta$, $0<\theta<1$, we have
$\nu([0,b^{-m}])=(1-\theta)^m$ and hence $\nu(\{0\})=0$.
Corollary~\ref{measurecor} shows that the exponents in
Corollary~\ref{allbases} give $L^p$ density without the constant
for all $b,\theta$ and $0<p<\infty$. The cutoffs $\chi_n$ used there satisfy
\[
 \norm{g-\chi_{b^m}g}_{L^p(K_b,\nu)}
 \le (1-\theta)^{m/p}\norm{g}_{K_b}\qquad(g\in C(K_b)).
\]

Self-similarity also determines the radius in Proposition~\ref{analytic}.
\emph{If $\M(\Lambda)$ is not dense in $C(K_b)$, then $R=1$.}
To see this, fix the rightmost copy $J=K_b\cap[a,1]$ at level $j\ge1$,
where $a=1-b^{-j}$.
Since $R$ is a left limit point, the basic intervals $[c,c+h]$
containing $R$ have $c<R$. At a sufficiently fine level the affine map
$T(x)=c+h(x-a)/(1-a)$ takes $J$ onto $K_b\cap[c,c+h]$ and has
$T(0)\ge0$ since $c\to R>0$ and $h\to0$.

Choose $m$ with $d_m^{1/m}>c$. All the nodes in
\eqref{cardinal} lie in $[c,R]$. Replacing them by $T^{-1}(t_i)\in J$
cannot increase any $|\ell_i(0)|$ by \cite[Lemma~5.3]{BE97}
(left translation followed by dilation). Since
$\sum_i|\ell_i(0)|\le1/d_m$ by \eqref{cardinal}, interpolation of
$x^{-m}P$ at these new nodes gives
$\norm{P}_{[0,a]}\le d_m^{-1}\norm{P}_{K_b}$ for $P\in V$.
As in Proposition~\ref{analytic}, each $f\in H$ therefore agrees
on $K_b\cap(0,a)$ with a function analytic on $(0,a)$. If $R<1$, choose $a$ with $K_b\cap(R,a)\ne\varnothing$. Then
$(x-R)_+\in H$ vanishes on $K_b\cap(0,R)$ but not on $K_b\cap(0,a)$,
contradicting the identity theorem.

\subsection{Further questions}

For $\lambda_n=n(\log(n+1))^\beta$, $\beta>0$, we prove in
\cite[Theorem~A]{Fractal} that density on $K_b$ holds exactly when
$\beta\le\log b/\log 2$, both in $C(K_b)$ and in $L^p$ for every
Bernoulli measure above. For singular measures with support $[0,1]$,
even equivalent measures can differ as to the existence of a sparse
complete system \cite[Theorem~A]{Borel}. We also give a criterion for
adjoining negative powers when $\nu([0,t])\asymp t^\alpha$ near zero
for some $\alpha>0$ \cite[Theorem~E]{Borel}.

 The following questions remains open: Can a single sparse $\Lambda\subseteq\N$ give uniform density on one
of two self-similar Cantor sets of the same Hausdorff dimension and
fail on the other, even if both have disjoint basic intervals?
On the ternary Cantor set, does density of $\M(\Lambda)$ in $L^2(\sigma_3)$
imply density in $C(K_3)$ for every sparse $\Lambda\subseteq\N$?

 \section*{Acknowledgements}
AI tools were used during the preparation of the paper to assist with the elaboration of some proof details, checking calculations, and improving the exposition. All mathematical statements and proofs were verified by the authors. The authors take full responsibility for the paper.

\begingroup
\small
\pdfbookmark[1]{References}{bib}

\endgroup
\end{document}